\documentclass[11pt]{amsart}
\usepackage{amssymb,amsmath,xcolor}
\usepackage[margin=2.6cm,top=2.3cm,bottom=2.3cm]{geometry}
\usepackage[colorlinks=true,linkcolor=blue,citecolor=blue,urlcolor=blue]{hyperref}
\usepackage{enumitem}

\newtheorem{theorem}{Theorem}[section]

\newtheorem{lemma}[theorem]{Lemma}
\newtheorem{corollary}[theorem]{Corollary}
\newtheorem*{theoremA}{Theorem A}
\newtheorem*{theoremB}{Theorem B}
\newtheorem*{theoremC}{Theorem C}
\newtheorem*{theoremD}{Theorem D}
\theoremstyle{definition}

\newtheorem{question}{Question}
\theoremstyle{remark}

\newcommand{\V}{\mathcal V}
\newcommand{\supp}{\operatorname{supp}}
\newcommand{\R}{\mathbb R}

\title{Completeness and embeddings of free uniform topological vector spaces}
\author{Evgenii Reznichenko}
\address{Department of General Topology and Geometry, Faculty of Mechanics and Mathematics,\newline Lomonosov Moscow State University, Moscow, Russia}
\address{Shenzhen MSU-BIT University, Shenzhen, China}
\email{erezn@inbox.ru}
\date{}

\begin{document}

\begin{abstract}
{We prove that the free topological vector space $V(X)$ over a Tychonoff space $X$ is complete if and only if $X$ is Dieudonn\'e complete, answering a question of Gabriyelyan and Morris. Its completion is canonically isomorphic to $V(\mu X)$, where $\mu X$ is the Dieudonn\'e completion of $X$. For a subspace $Y\subset X$, the canonical linear map $V(Y)\to V(X)$ is a topological embedding if and only if $Y$ is $P$-embedded in $X$. These results follow from stronger theorems for uniform spaces. For a separated uniform space $X$, let $V_u(X)$ be the free topological vector space defined using uniformly continuous maps into topological vector spaces. We prove that $V_u(X)$ is complete if and only if $X$ is complete, that its completion is $V_u(\widehat X)$, and that $V_u$ preserves uniform embeddings. The same method yields an alternative proof of the completeness theorem for free Abelian uniform groups.}
\end{abstract}
\maketitle
\section{Introduction}
For a Tychonoff space $X$, the free topological vector space $V(X)$ over $X$ is a topological vector space containing $X$ as a closed Hamel basis and having the following universal property: every continuous map $f:X\to E$ into a topological vector space $E$ extends uniquely to a continuous linear map $\bar f:V(X)\to E$. Gabriyelyan and Morris \cite[Corollary~3.3 and Proposition~5.11]{GM17} proved that $V(X)$ is complete whenever $X$ is a $k_\omega$-space and that completeness of $V(X)$ implies Dieudonn\'e completeness of $X$. They posed the following question.
\begin{question}[{\cite[Question~5.12]{GM17}}]
Let $X$ be a Dieudonn\'e complete Tychonoff space. Is $V(X)$ complete?
\end{question}
{Sipacheva and Tkachenko \cite[Problem~3.4]{ST26} recently reiterated this question. We answer it affirmatively and, more generally, establish the corresponding result for arbitrary separated uniform spaces.}
\begin{theoremA}
{For a Tychonoff space $X$, the space $V(X)$ is complete if and only if $X$ is Dieudonn\'e complete. Its completion is canonically isomorphic to $V(\mu X)$.}
\end{theoremA}
{The completeness problem for free topological algebraic objects has a long history. Write $F(X)$, $A(X)$ and $B(X)$ for the free topological, free Abelian and free Boolean topological groups, respectively, in the Markov sense. In 1983, Tkachenko \cite[Theorem~4]{Tk83} established that $A(X)$ is complete if and only if $X$ is Dieudonn\'e complete. An alternative proof was subsequently obtained by Uspenskij as a consequence of his theorem on the completeness of the space of measures with compact support \cite[Theorem~5, p.~679]{Us90}. {A revised proof is presented in the monograph of Arhangel'skii and Tkachenko \cite[Theorem~7.9.6]{AT08}; see also the comment on p.~514 concerning the gap in the original proof.} For non-Abelian free groups, Uspenskij proved Weil completeness for products of stratifiable spaces \cite[Theorem~3]{Us90}; Sipacheva later established Weil completeness for arbitrary Dieudonn\'e complete spaces \cite{Si00}.}

{For the free locally convex space $L(X)$, the situation is different: its completion is $M_c(\mu X)$, the space of Radon measures with compact support on the Dieudonn\'e completion, with the topology described in \cite[Theorem~5]{Us90}. Thus $L(X)$ is complete if and only if $X$ is Dieudonn\'e complete and every compact subset of $X$ is finite.}

{For a variety $\V$ of topological algebras, denote by $F^{\V}(X)$ the free object over $X$, whenever it exists (see \cite{Pe93,LM20}). Following the terminology of \cite{Ba17,BB23}, an object is called \emph{$\V$-closed} if its image under every topological algebraic embedding into an object of $\V$ is closed. For the Hausdorff groups and vector spaces considered here, this property is equivalent to completeness in the two-sided group uniformity, since the completion belongs to the same class. This leads to the general question:}
\begin{question}
Describe the spaces $X$ for which $F^{\V}(X)$ is $\V$-closed.
\end{question}
\begin{question}
For which pairs of Tychonoff spaces $Y\subset X$ is the canonical homomorphism $F^{\V}(Y)\to F^{\V}(X)$ a topological embedding?
\end{question}
{Every Tychonoff space $X$ carries its fine uniformity $\mathcal U_X$, generated by all continuous pseudometrics. Dieudonn\'e completeness is precisely completeness with respect to this uniformity. In the uniform setting, we consider free objects $F^{\V}_u(X)$ characterized by the analogous universal property for uniformly continuous maps, using the two-sided group uniformity for groups and the additive uniformity for vector spaces. For the fine uniformity these objects coincide with their topological counterparts. Two natural questions are the following.}
\begin{question}
For which separated uniform spaces $X$ is $F^{\V}_u(X)$ complete?
\end{question}
\begin{question}
For which uniform subspaces $Y\subset X$ is the canonical homomorphism $F^{\V}_u(Y)\to F^{\V}_u(X)$ a topological embedding?
\end{question}
{Let $F_u(X)$, $A_u(X)$ and $B_u(X)$ denote the corresponding free uniform groups. The uniform counterpart of Tkachenko's theorem is stated as Exercise~7.9.a in \cite{AT08}, and the corresponding description of the completion of $A_u(X)$ is given as Exercise~7.9.b. {The proof of Theorem~7.9.6 in that monograph can be adapted to arbitrary separated uniform spaces without essential changes. Thus we regard the completeness theorem for free Abelian uniform groups as the uniform version of Tkachenko's theorem.} Moreover, Megrelishvili and Shlossberg \cite[Section~4.2]{MS13} treat the uniform completeness theorem as an established result, referring to p.~497 of \cite{AT08}, and identify its fine-uniformity case with the theorem of Tkachenko and Uspenskij. It is therefore somewhat surprising that the completeness question for $A_u(X)$ was raised again by Sipacheva and Tkachenko \cite[Problem~3.2]{ST26}. In the present paper we give an alternative proof of this theorem and, by the same method, establish its counterpart for free uniform topological vector spaces.}

{Sipacheva and Tkachenko \cite[Theorem~2.1, Corollary~2.8 and Theorem~2.14]{ST26} proved that $B_u(X)$ is complete if and only if $X$ is complete, that $B_u$ preserves uniform embeddings, and that the completion of $B_u(X)$ is canonically isomorphic to $B_u(\widehat X)$, where $\widehat X$ denotes the uniform completion. The analogous embedding result for $A_u$ follows from the description of its topology by Graev extensions (see \cite[Introduction]{ST26}) and the extension theorem for bounded uniform pseudometrics \cite[Problem~8.5.6(a)]{Eng}.}

{For non-Abelian free uniform groups, see also the neighborhood description in \cite[Theorem~2.5]{Pe93}. Nummela \cite[p.~82]{Nu82} asked whether $F_u(X)$ is Raikov complete whenever $X$ is complete. Sipacheva and Tkachenko \cite[Problems~3.2--3.3]{ST26} ask related questions for varieties of topological groups. Nummela \cite[Theorem~4(i)]{Nu82} also proved that the canonical homomorphism $F_u(Y)\to F_u(X)$ is a topological embedding whenever $Y$ is a dense uniform subspace of $X$. We ask the following question for arbitrary subspaces.}
\begin{question}
Is the canonical homomorphism $F_u(Y)\to F_u(X)$ a topological embedding for every uniform subspace $Y$ of a separated uniform space $X$?
\end{question}
{Write $V_u(X)$ for the free topological vector space over a separated uniform space $X$, studied by Banakh and Leiderman \cite[Section~5]{BL18}. Our main completeness result is as follows.}
\begin{theoremB}
{For every separated uniform space $X$, $V_u(X)$ is complete if and only if $X$ is complete. The completion of $V_u(X)$ is canonically isomorphic to $V_u(\widehat X)$. The corresponding assertions hold for $A_u(X)$.}
\end{theoremB}
{The proof uses a new argument for completeness of finite layers, based on averaging restrictions of finite sums to subsets of their supports. {Unlike the measure-theoretic approaches to completion of free locally convex spaces in \cite[Chapter~7]{Fl84} and \cite[Section~6]{Us90}, this argument does not require local convexity.} The diagonal step is an adaptation of the method of Tkachenko \cite{Tk83,AT08} and Sipacheva and Tkachenko \cite{ST26}.}

{The embedding problem for free topological groups was solved by Sipacheva \cite{Si00}, following earlier results of Pestov and Uspenskij. For free Abelian groups the embedding criterion is due to Tkachenko \cite[Lemma~4 and the subsequent remark]{Tk83}; the same criterion holds for free locally convex spaces \cite[Section~1]{Us90}. {Sipacheva \cite[Theorem~4]{Si15} established the corresponding criterion for free Boolean groups.} A subspace $Y$ of a Tychonoff space $X$ is called \emph{$P$-embedded} if every continuous pseudometric on $Y$ extends continuously to $X$. Equivalently, $\mathcal U_Y=\mathcal U_X|_Y$. We establish the analogous result for free topological vector spaces.}
\begin{theoremC}
For $Y\subset X$, the canonical map $V(Y)\to V(X)$ is a topological embedding if and only if $Y$ is $P$-embedded in $X$.
\end{theoremC}
{This is a consequence of a particularly simple uniform embedding theorem.}
\begin{theoremD}
For every uniform subspace $Y$ of a separated uniform space $X$, the canonical linear map $V_u(Y)\to V_u(X)$ is a topological embedding. {Moreover, $\overline{E(Y)}^{\,V_u(X)}=E(\overline Y^{\,X})$, where $E(Z)$ denotes the linear span of $Z$ in $V_u(X)$.}
\end{theoremD}
{The uniform formulation explains the condition of $P$-embeddedness: the fine uniformity of a subspace need not be inherited from the ambient space. Similarly, Theorem~A is the fine-uniformity case of Theorem~B. Section~2 gives the preliminary facts, Section~3 proves the completeness theorem, and Section~4 establishes the embedding theorem and its topological consequence.}

\section{Preliminaries}
{All uniform spaces are separated, all topological groups are Hausdorff, and all topological vector spaces are real and Hausdorff. Completeness is taken with respect to the additive uniformity in the Abelian cases. A pseudometric $d$ on $X$ is called \emph{uniform} if the identity map from $X$ to the pseudometric space $(X,d)$ is uniformly continuous. Such pseudometrics generate the uniformity of $X$.}

{For $R=\mathbb R$ or $R=\mathbb Z$, write $G_R(X)$ for $V_u(X)$ or $A_u(X)$, respectively. In the Markov convention their underlying algebraic objects are the free $R$-modules with basis $X$. The canonical inclusion is uniformly continuous, and every uniformly continuous map into a Hausdorff real topological vector space or an Abelian topological group, respectively, has a unique continuous linear or homomorphic extension. Write $E(X)$ for the real free vector space with basis $X$. For an element $u$, $\supp u$ is the finite set of basis points with nonzero coefficients in its unique reduced representation.}

{The canonical inclusion $X\to G_R(X)$ is a uniform embedding. Indeed, for every bounded uniform pseudometric $d$ on $X$, the map $x\mapsto d(x,\cdot)$ into the Banach space $\ell_\infty(X)$ is uniformly continuous and satisfies $\|d(x,\cdot)-d(y,\cdot)\|_\infty=d(x,y)$. Its continuous extension to $G_R(X)$ shows that the induced uniformity contains all entourages defined by such pseudometrics; the reverse inclusion follows from the uniform continuity of the canonical inclusion. When $X$ carries its fine uniformity, $V_u(X)=V(X)$ and $A_u(X)=A(X)$ canonically.}

{An \emph{F-seminorm} on a real vector space is a function $p:E\to[0,\infty)$ satisfying $p(u+v)\le p(u)+p(v)$, $p(tu)\le p(u)$ for $|t|\le1$, and $p(tu)\to0$ as $t\to0$ for every $u$. A \emph{prenorm} on an Abelian group satisfies $p(0)=0$, $p(-u)=p(u)$ and subadditivity. The topology of a topological vector space (respectively, Abelian group) is generated by its continuous F-seminorms (respectively, prenorms). Bounded ones suffice, by truncation at one.}

\section{Completeness of free uniform objects}
\begingroup
\begin{lemma}\label{l:mask}
Let $G=G_R(X)$, and let $p\le1$ be a continuous F-seminorm in the real vector case or a continuous group prenorm in the Abelian group case. Let $d$ be a uniform pseudometric on $X$ and $L>0$. For each $L$-Lipschitz function $h:(X,d)\to[0,1]$ and $t\in[0,1]$ define an algebraic $R$-linear operator by
\[
 P_{h,t}\left(\sum_{x\in X}a_x x\right)=\sum_{h(x)>t}a_x x.
\]
Then
\[
 q(u)=\sup_h\int_0^1 p(P_{h,t}u)\,dt
\]
is a continuous F-seminorm or group prenorm, respectively.
\end{lemma}
\begin{proof}
The integrands are step functions, and the supremum is taken over all the indicated Lipschitz functions. In particular, $0\le q\le1$. Subadditivity, symmetry, and, in the real case, $q(\lambda u)\le q(u)$ for $|\lambda|\le1$ follow from the corresponding properties of $p$. For a fixed $u$ all the elements $P_{h,t}u$ belong to a finite set of restrictions of $u$ to subsets of its support. Thus $q(\lambda u)\to0$ as $\lambda\to0$ in the real case. Such a function defines a possibly non-Hausdorff vector topology: for bounded $|\lambda|\le M$, $q(\lambda v)\le \lceil M\rceil q(v)$ when $M\ge1$, which, together with continuity on each scalar line, gives joint continuity of scalar multiplication. In the Abelian group case the prenorm defines a possibly non-Hausdorff group topology.

For $x,y\in X$, if both basis points are retained, the integrand is $p(x-y)$; if only one is retained, it is at most one. The measure of the latter set of parameters is $|h(x)-h(y)|$. Hence
\[
 q(x-y)\le p(x-y)+Ld(x,y).
\]
The basis map into the space with topology generated by $q$ is therefore uniformly continuous. Factor by the zero kernel of $q$ to obtain a Hausdorff object of the same category. The universal property yields continuity of the quotient map from $G$, and hence continuity of $q$. No continuity of the individual operators $P_{h,t}$ is required.
\end{proof}

For $n\ge1$ put $K_n=[-n,n]$ in the real case and $K_n=\{-n,\ldots,n\}$ in the integer case. These are compact coefficient spaces (with the discrete topology in the Abelian group case). Put
\[
 C_n=\left\{\sum_{i=1}^n a_i x_i:a_i\in K_n,\ x_i\in X\right\}.
\]
Set $C_0=\{0\}$. We may assume $X\ne\varnothing$, since otherwise the free object is trivial. Zero coefficients are permitted, so these layers increase, exhaust $G$, and satisfy $C_n+C_k\subset C_{n+k}$ and $-C_n=C_n$.

\begin{lemma}\label{l:layers}
If $X$ is complete, every $C_n$ is complete in the group uniformity inherited from $G_R(X)$.
\end{lemma}
\begin{proof}
Let $\mathcal F$ be a Cauchy filter on $C_n$. Extend it to an ultrafilter $\mathcal F^*$ and lift $\mathcal F^*$ to an ultrafilter $\mathcal H$ on $K_n^n\times X^n$ along the surjection $(a_i,x_i)_{i=1}^n\mapsto u=\sum_i a_i x_i$. This is possible by taking an ultrafilter extending the filter of inverse images. All statements of convergence of the coordinates below refer to $\mathcal H$. Compactness gives $a_i\to b_i\in K_n$ for all $i$.

Let $I$ be the indices for which the projected ultrafilter of $x_i$ on $X$ is Cauchy, and $J=\{1,\ldots,n\}\setminus I$. For $i\in I$ completeness gives $x_i\to y_i\in X$. We will show that $u\to u_0=\sum_{i\in I}b_i y_i\in C_n$. The sum over $I$ converges to $u_0$ by continuity (in the Abelian group case each coefficient is eventually equal to $b_i$ in the ultrafilter). It remains to prove that the sum over $J$ tends to zero. If $J$ is empty this is immediate.

For each $j\in J$, failure of the Cauchy condition gives a uniform pseudometric $d_j$ and a number $r_j>0$ such that no open $d_j$-ball of radius $r_j$ belongs to the projected ultrafilter: otherwise such a ball, of diameter at most $2r_j$, would satisfy the particular entourage witnessing failure of the Cauchy condition. Take $d=\max_{j\in J}d_j$ and $r=\min_{j\in J}r_j>0$. For every finite nonempty $S\subset X$, the set of tuples satisfying $d(x_j,S)\ge r$ for all $j\in J$ belongs to $\mathcal H$. Indeed, the complement for each $j$ is a finite union of balls not in its projected ultrafilter.

Fix a continuous $p\le1$ as in Lemma~\ref{l:mask} and $\varepsilon>0$. Apply that lemma with the pseudometric $d$ chosen above and $L=2/r$ to obtain $q$. Since $\mathcal F$ is Cauchy, choose $F\in\mathcal F$ with $q(u-v)<\varepsilon$ for $u,v\in F$. Fix $v\in F$ and a finite nonempty $S\subset X$ containing $\operatorname{supp}v$ and all $y_i$, $i\in I$. Define
\[
 h(x)=\min\{1,\max\{0,2d(x,S)/r-1\}\}.
\]
This is an admissible function, zero on the $r/2$-neighborhood of $S$ and one at distance at least $r$ from $S$. Since $d$ is uniform, $x_i\to y_i$ for $i\in I$ implies that $h(x_i)=0$ on an element of $\mathcal H$. By the previous paragraph, $h(x_j)=1$ for $j\in J$ on an element of $\mathcal H$. Also $u\in F$ on an element of $\mathcal H$. On the intersection of these finitely many sets, $P_{h,t}(u-v)=\sum_{j\in J}a_jx_j$ for every $0<t<1$, because $h$ vanishes on the support of $v$. In particular,
\[
 p\left(\sum_{j\in J}a_j x_j\right)\le q(u-v)<\varepsilon.
\]
As bounded continuous F-seminorms or bounded continuous group prenorms generate the respective topology, the sum over $J$ tends to zero along $\mathcal H$. Thus $\mathcal F^*$ converges to $u_0\in C_n$. A Cauchy filter with a convergent finer filter converges to the same point, proving the lemma.
\end{proof}

\begin{lemma}\label{l:boundedpieces}
For every sequence $(U_i)_{i\ge1}$ of zero-neighborhoods in $G_R(X)$, there are symmetric sets $W_i$ containing zero with $W_i\subset U_i\cap C_3$ such that $\bigcup_{k\ge1}(W_1+\cdots+W_k)$ is a zero-neighborhood.
\end{lemma}
\begin{proof}
In the real case choose a symmetric entourage $D_i$ such that $\{t(x-y):(x,y)\in D_i,\ |t|\le1\}$ lies in a zero-neighborhood $U'_i$ with $U'_i+U'_i\subset U_i$. Existence follows from uniform continuity of the basis map and balanced zero-neighborhoods. For each $x\in X$ choose $b_i(x)\in(0,1]$ with $[-b_i(x),b_i(x)]x\subset U'_i$. Take $W_i$ to be the sum of these two sets of differences and scalar multiples. The asserted neighborhood property is precisely the neighborhood description in \cite[Theorem~5.1]{BL18}, with the directed family $\mathbb R^X$ and functions $1/b_i$. The separate finite sums there may be padded by zeros to have the same number of terms. Clearly $W_i\subset C_3$.

In the Abelian group case, the analogous neighborhood description is given in \cite[Section~3.2]{MS13}. Choose symmetric entourages $D_i$ so that $W_i=\{x-y:(x,y)\in D_i\}\subset U_i$. For completeness, the sets $W(D)=\bigcup_{k\ge1}(W_1+\cdots+W_k)$ for all sequences of symmetric entourages form a local base of a possibly non-Hausdorff group topology on the abstract Abelian group. Intersections are refined by coordinatewise intersections; to refine the sum of two copies of a neighborhood use $D'_i=D_{2i-1}\cap D_{2i}$. For any $u\in W_1+\cdots+W_k$, the neighborhood formed from the tail $D_{k+1},D_{k+2},\ldots$ translates by $u$ into $W(D)$. Symmetry gives continuity of inversion. The basis inclusion is uniformly continuous because $W(D)$ contains the differences associated with $D_1$. Joining this topology with the original Hausdorff group topology still makes the basis inclusion uniformly continuous. By the universal property this joined topology is no finer than the original topology. Thus every $W(D)$ is a neighborhood in $G_R(X)$. Here $W_i\subset C_2\subset C_3$.
\end{proof}

\begin{theorem}\label{t:maskcomplete}
For every complete separated uniform space $X$, both $V_u(X)$ and $A_u(X)$ are complete.
\end{theorem}
\begin{proof}
Write $G=G_R(X)$. Suppose a Cauchy filter $\mathcal F$ does not converge. In the Hausdorff group completion of $G$ it has a limit $z\notin G$. By Lemma~\ref{l:layers}, each $C_{4n}$ is complete, hence closed in that completion. Consequently we can choose $F_n\in\mathcal F$ and symmetric zero-neighborhoods $U_n$ of $G$ such that
\[
 (F_n+U_n+U_n)\cap C_{4n}=\varnothing,\qquad
 U_{n+1}+U_{n+1}\subset U_n.
\]
Indeed, choose a symmetric neighborhood $O$ of zero in the completion with $(z+O+O+O)\cap C_{4n}=\varnothing$. Take $F_n\subset z+O$ from $\mathcal F$ and $U_n\subset O\cap G$, shrinking $U_n$ to ensure the nesting condition.

Apply Lemma~\ref{l:boundedpieces} and let $W=\bigcup_{k\ge1}(W_1+\cdots+W_k)$. For each $n$, the initial $n-1$ pieces sum into $C_{3(n-1)}$, and every finite tail starting with $W_n$ sums into $U_n+U_n$ (backward induction using $U_{i+1}+U_{i+1}\subset U_i$). By padding a shorter sum with zeros we obtain
\[
 C_n+W\subset C_{4n}+U_n+U_n.
\]
Symmetry of $U_n$ gives $F_n\cap(C_n+W)=\varnothing$. But the Cauchy condition gives $F\in\mathcal F$ with $F-F\subset W$. Fix $u\in F$ and $n$ with $u\in C_n$. Then $F\subset C_n+W$, so $F\cap F_n=\varnothing$, contradicting the filter property.
\end{proof}

\begin{corollary}\label{c:maskcompletion}
For $R=\mathbb R$ or $R=\mathbb Z$ and every separated uniform space $X$, the object $G_R(X)$ is complete if and only if $X$ is complete, and $\widehat{G_R(X)}\cong G_R(\widehat X)$ canonically. In particular, $V(X)$ is complete if and only if $X$ is Dieudonn\'e complete and $\widehat{V(X)}\cong V(\mu X)$.
\end{corollary}
\begin{proof}
The completion of $G_R(X)$ is again an object of the same category. The map $X\to\widehat{G_R(X)}$ extends uniformly continuously to $\widehat X$. The universal property gives a continuous homomorphism (linear in the real case) from $G_R(\widehat X)$ to $\widehat{G_R(X)}$. It follows that the canonical map $j:G_R(X)\to G_R(\widehat X)$ is a topological embedding: its composition with this extension is the completion embedding. The image of $j$ is dense since its closure contains the copy of $\widehat X$ and hence the object generated by that copy. By Theorem~\ref{t:maskcomplete}, $G_R(\widehat X)$ is complete. This proves the asserted formula by uniqueness of completion. If $X$ is not complete, $j$ is not surjective, since a new point of $\widehat X$ is a new basis element. Thus $G_R(X)$ cannot be complete. Finally, for a Tychonoff space use its fine uniformity and the fact that its uniform completion is the fine uniformity of its Dieudonn\'e completion.
\end{proof}

\endgroup
\section{Canonical embeddings of uniform free vector spaces}\label{s:closed}

{We prove Theorem~D by means of the finite-graph technique of Banakh and Leiderman \cite[Theorem~5.5, p.~222]{BL18}.}

\begin{theorem}\label{t:uniformembed}
{
For every uniform subspace $Y$ of a separated uniform space $X$, the canonical linear map $V_u(Y)\to V_u(X)$ is a topological embedding. {Moreover, $\overline{E(Y)}^{\,V_u(X)}=E(\overline Y^{\,X})$.}
}
\end{theorem}
\begin{proof}
{
The case $Y=\varnothing$ is trivial. Identify the underlying vector spaces with $E(Y)$ and $E(X)$. The canonical linear map is continuous and injective by the universal property and the algebraic identification. By \cite[Theorem~5.1, p.~219]{BL18}, the sets of finite sums with at most one summand from each of the sets
\[
\begin{aligned}
 A_i&=\{t(x-x'): x,x'\in X,\ |t|\le1,\ d(x,x')<\delta_i\},\\
 B_j&=\{tx: x\in X,\ |t|\le 2^{-j}b_j(x)\},
\end{aligned}
\]
where $i$ ranges over positive odd integers, $j$ over positive even integers, $d$ is a {uniform pseudometric}, $\delta_i>0$, and $0<b_j(x)\le1$, are zero neighborhoods in $V_u(X)$. Indeed, reindex the two sequences in the cited formula by odd and even integers, respectively, take the directed family to be $\R^X$, and use the function $x\mapsto 2^j/b_j(x)$ for the scalar bound. Missing summands may be filled with zeros.

{It suffices to find such a neighborhood $W$ with $p(u)<1$ for all $u\in W\cap E(Y)$, for each continuous F-seminorm $p$ on $V_u(Y)$ (rescaling $p$ gives arbitrary positive bounds). Fix $p$ and $\varepsilon_i=2^{-i-3}$ for all $i\ge1$. Uniform continuity of the basis inclusion gives a bounded {uniform pseudometric} $d$ on $X$ and positive $\eta_i$ such that
\[
 d(y,y')<\eta_i\ \Longrightarrow\ p(y-y')<\varepsilon_i\quad(y,y'\in Y).
\]
Indeed, for each $i$ choose an entourage of $X$ whose trace on $Y$ gives this estimate, choose a {uniform pseudometric} $d_i\le1$ and $r_i>0$ whose $r_i$-ball about the diagonal is contained in that entourage, and put $d=\sum_{i\ge1}2^{-i}d_i$ and $\eta_i=2^{-i}r_i$. Choose positive $\delta_i$ (for all integers $i\ge1$) with $3\sum_{k\ge i}\delta_k<\eta_i$; for instance, take $\delta_k=2^{-k-4}\min(1,\eta_1,\ldots,\eta_k)$. For each even $j$ and each $x\in X$, choose $y_j(x)\in Y$ with $d(x,y_j(x))<d(x,Y)+\delta_j$, taking $y_j(x)=x$ for $x\in Y$. By continuity of scalar multiplication, choose $b_j(x)\in(0,1]$ such that $p(ty_j(x))<\varepsilon_j$ for $|t|\le b_j(x)$.}

{Let $W$ be the neighborhood corresponding to these choices and let $u\in W\cap E(Y)$. Write
\[
 u=\sum_{i\in {I_1}}a_i(x_i-x'_i)+\sum_{j\in {I_2}}t_jz_j,
\]
where ${I_1}$ is a finite set of odd indices, ${I_2}$ a finite set of even indices, and the terms satisfy the corresponding bounds. Take all basis points appearing in the expression as vertices, marking every vertex in $Y$. Regard each pair $(x_i,x_i')$ as an edge of index $i$. Process the edge and scalar indices in decreasing order. Initially each vertex is a separate component. At an edge index $i$, join distinct components unless both are marked; ignore edges whose endpoints lie in the same component. Only the edges used to join components are retained in a forest. Each component thus has at most one marked vertex. At a scalar index $j$, record its summand in the component containing $z_j$ if that component is unmarked; otherwise assign it immediately to the marked vertex. When two unmarked components are joined, combine their records. Whenever an unmarked component joins a marked one, assign all its recorded terms together to that marked vertex. Terms left in unmarked components at the end are assigned to zero.}

{Let ${T}$ be the linear map on the span of the vertices sending each vertex in a final component to its mark, or to zero if it has no mark. It fixes all vertices belonging to $Y$. Since $u\in E(Y)$, the uniqueness of the basis representation implies ${T}(u)=u$. The contribution under ${T}$ of every retained edge and every edge ignored because its endpoints belong to the same component is zero. An edge $i$ rejected between two marked components contributes $a_i(y-y')$ where the path between the marks consists of that edge and previously joined edges of larger index, with no repetitions. Thus $d(y,y')<\sum_{k\ge i}\delta_k<\eta_i$ and its contribution has $p$-value $<\varepsilon_i$.}

{If, at a scalar index $j$, the vertex $z_j$ lies in a component with mark $y$, the path from $z_j$ to $y$ uses only edges of index $>j$, so
\[
 d(y,y_j(z_j))\le d(y,z_j)+d(z_j,y_j(z_j))
 <2\sum_{k\ge j}\delta_k+\delta_j<\eta_j.
\]
Since $|t_j|\le 2^{-j}b_j(z_j)\le b_j(z_j)\le1$, we have
\[
 p(t_jy)\le p(t_jy_j(z_j))+p(t_j(y-y_j(z_j)))<2\varepsilon_j.
\]}

{When an edge of index $i$ joins an unmarked component to a marked one with mark $y$, let $H$ be the set of recorded scalar indices in the former component. If $H$ is empty, there is nothing to estimate. Otherwise, every $j\in H$ is greater than $i$. Choose $j_0\in H$ maximizing $b_j(z_j)$ and put $t=\sum_{j\in H}t_j$. Then
\[
 |t|\le\sum_{j\in H}2^{-j}b_j(z_j)\le b_{j_0}(z_{j_0})\le1.
\]
The path from $z_{j_0}$ to $y$ uses distinct edges of index at least $i$. In particular,
\[
\begin{aligned}
 d(y,y_{j_0}(z_{j_0}))
 &\le d(y,z_{j_0})+d(z_{j_0},y_{j_0}(z_{j_0}))\\
 &<2\sum_{k\ge i}\delta_k+\delta_{j_0}\le3\sum_{k\ge i}\delta_k<\eta_i.
\end{aligned}
\] The recorded scalar terms contribute $ty$ in total, with
\[
 p(ty)\le p(ty_{j_0}(z_{j_0}))+p(t(y-y_{j_0}(z_{j_0})))
 <\varepsilon_{j_0}+\varepsilon_i\le 2\varepsilon_i.
\]
A mark, once acquired, never changes. Thus these assignments give exactly the contributions to ${T}(u)$, each scalar term being counted once, and the total contribution of at most one collection of recorded scalar terms being estimated at each joining edge. By subadditivity, $p(u)\le 2\sum_{i\ge1}\varepsilon_i=1/4<1$. This proves the embedding assertion.}

If $Y$ is closed and $u\notin E(Y)$, choose a point $x$ of its support outside $Y$. Let $C=Y\cup(\supp u\setminus\{x\})$, which is closed and does not contain $x$. Choose a bounded {uniform pseudometric} $\rho$ and $r>0$ such that $\rho(x,z)\ge r$ for all $z\in C$. The bounded uniformly continuous function $z\mapsto\max(0,1-\rho(x,z)/r)$ is one at $x$ and zero on $C$. Its linear extension vanishes on $E(Y)$ and is nonzero at $u$. Hence $E(Y)$ is closed. {For arbitrary $Y$, the closedness just proved gives $\overline{E(Y)}^{\,V_u(X)}\subset E(\overline Y^{\,X})$. Conversely, continuity of the basis inclusion yields $\overline Y^{\,X}\subset\overline{E(Y)}^{\,V_u(X)}$, and the latter is a linear subspace. This proves the equality.}
}
\end{proof}

\begin{corollary}
{For a subspace $Y$ of a Tychonoff space $X$, the canonical linear map $V(Y)\to V(X)$ is a topological embedding if and only if $Y$ is $P$-embedded in $X$.}
\end{corollary}
\begin{proof}
{If $Y$ is $P$-embedded, then its fine uniformity is the restriction of the fine uniformity of $X$ \cite[Section~1, p.~658]{Us90}. Theorem~\ref{t:uniformembed} gives sufficiency. Conversely, a topological linear embedding is a uniform embedding for the additive uniformities. Since the canonical inclusions of $Y$ and $X$ induce their respective fine uniformities, these uniformities must agree on $Y$.}
\end{proof}
\begin{corollary}
{If $Y$ is a closed subspace of a metrizable space $X$, then $V(Y)$ is a closed topological subspace of $V(X)$.}
\end{corollary}
\begin{proof}
{Every closed subspace of a metrizable space is $P$-embedded; apply Theorem~\ref{t:uniformembed} to the fine uniformities.}
\end{proof}

\end{document}